\documentclass[11pt]{article}

\usepackage[a4paper,scale=0.83]{geometry}
\usepackage[T1]{fontenc}
\usepackage{amsmath,amssymb}
\usepackage{mathrsfs}
\usepackage{amsthm}
\usepackage[affil-sl]{authblk}
\usepackage{dsfont}

\newtheorem{theorem}{Theorem}
\newtheorem{proposition}[theorem]{Proposition}
\newtheorem{lemma}[theorem]{Lemma}
\newtheorem*{theorem*}{Theorem}

\newcommand{\1}{\mathds{1}}
\newcommand{\cC}{\mathcal{C}}
\newcommand{\cE}{\mathcal{E}}
\newcommand{\cF}{\mathcal{F}}
\newcommand{\cI}{\mathcal{I}}
\newcommand{\cL}{\mathcal{L}}
\newcommand{\de}{\operatorname{d}}
\newcommand{\sG}{\mathscr{G}}
\DeclareMathOperator{\e}{\mathbb{E}}
\DeclareMathOperator{\p}{\mathbb{P}}
\DeclareMathOperator{\var}{\mathbb{V}{\rm ar}}

\usepackage[hyperfootnotes=false]{hyperref} \usepackage{orcidlink}

\title{The fractal dimension of the exceptional times of\\ the critical dynamical Erd\H{o}s--R\'enyi graph} 

\newcommand{\authoremail}[1]{\thanks{\href{mailto:#1}{\texttt{#1}}}}

\author[1]{John Fernley \orcidlink{0000-0002-6635-4341}%
\authoremail{john.fernley@warwick.ac.uk}}
  \author[1]{Brett Kolesnik \orcidlink{0000-0003-2604-6093}%
\authoremail{brett.kolesnik@warwick.ac.uk}}
\author[2]{Matthew I.~Roberts \orcidlink{0000-0003-4157-7861}%
\authoremail{mattiroberts@gmail.com}}

\affil[1]{University of Warwick Department of Statistics} 
\affil[2]{University of Bath Department of Mathematical Sciences} 
\date{December 8, 2026}

\usepackage[tt=false]{libertine}
\usepackage[maxnames=6, backend=bibtex, url=false, isbn=false, doi=false, style=alphabetic]{biblatex} 
\renewbibmacro{in:}{} 
\begin{document}

\maketitle

\begin{abstract}
The largest component of the critical Erd\H{o}s--R\'enyi graph $G(n,1/n)$, when rescaled by $n^{2/3}$, converges in distribution to a non-trivial random variable. Roberts and \c{S}eng\"ul showed that for the  \emph{dynamical} Erd\H{o}s--R\'enyi graph, when each edge refreshes at rate one, the largest component seen during the time interval $[0,1]$ has \emph{exceptional} order $n^{2/3}\log^{1/3}n$. They gave bounds on the prefactor, and conjectured that this converged to a constant limit $\beta = (8/3)^{1/3}$.

This conjecture was recently confirmed by Bhamidi, Budhiraja and Ray. In this article we have an independent short proof via an exponential tilt of the exploration process. The generalised statement for $\gamma\in\mathbb R$ is that when edges are refreshed at rate $n^\gamma$, the maximum component size on the time interval $[0,1]$, rescaled by $n^{2/3}\log^{1/3}n$, converges in probability to $[8(\gamma+1/3)_+]^{1/3}$.

For $\gamma\leq -1/3$, this limit is $0$ because the maximum instead has order $n^{2/3}$. For $\gamma>-1/3$ and graph processes independent across sizes, we also give the Hausdorff dimension of the $\limsup$ of times when the largest component exceeds the exceptional order with any constant factor.
\end{abstract}

\section{Introduction and results}

\emph{The current draft is a work in progress. The authors were working on the draft when they saw the work of Bhamidi, Budhiraja and Ray \cite{bhamidi2026sharp}, and so decided to post a version online as soon as possible. They will continue to check and polish the article over the coming weeks.}

We consider the critical dynamical Erd\H{o}s--R\'enyi graph of Roberts and \c{S}eng\"ul \cite{roberts18}, on vertex set $[n]:=\{1,\ldots,n\}$. Initially, $\sG_0^{(n)}\sim G(n,1/n)$. This is the stationary distribution of the dynamical random graph, in which each unordered pair of distinct vertices has an independent rate-one Poisson clock. Whenever its clock rings, the state of that edge is replaced by a $\mathrm{Bernoulli}(1/n)$ variable, independently of all clocks and all other replacements. The transition rates from absent to present and from present to absent are thus $1/n$ and $1-1/n$, respectively.

Write $L_1(G)$ for the size of the largest component of $G$, and omit the superscript $(n)$ when the graph size is clear. Roberts and \c{S}eng\"ul used noise sensitivity techniques, including randomised algorithms and pivotality, to bound the largest component seen on the unit interval.

\begin{theorem*}[{\cite[Theorem~1.1]{roberts18}}]
As $n \to \infty$
\[
\p\left( \max_{0\leq t\leq1}L_1(\sG_t) >\beta n^{2/3}\log^{1/3}n \right)\to
\begin{cases}
1 &\text{ if } \beta<(8/9)^{1/3},\\
0 &\text{ if } \beta>(8/3)^{1/3}.
\end{cases}
\]
\end{theorem*}

Roberts and \c{S}eng\"ul conjectured that the normalised maximum $\max_{0\leq t\leq1}L_1(\sG_t)/(n^{2/3}\log^{1/3}n)$ converges in probability to the upper constant $2/3^{1/3}$. They also asked how the maximum changes when each edge refreshes at rate $n^\gamma$, and conjectured the dimension $(1-3\beta^3/8)\vee0$ for a weak limit of the rate-one exceptional times \cite[Section~1.1]{roberts18}.

Shortly before the release of this work, Bhamidi, Budhiraja and Ray \cite{bhamidi2026sharp} proved the conjecture for the rate-one maximum via an auxiliary Markov chain hitting result. We now state their theorem.

\begin{theorem*}[{\cite[Theorem~1.2]{bhamidi2026sharp}}]
As $n\to\infty$,
\[
\frac{\max_{0\leq t\leq1}L_1(\sG_t)}{n^{2/3}\log^{1/3}n} \xrightarrow{\p} (8/3)^{1/3}.
\]
\end{theorem*}

Our first result generalises the rescaled limit to the model where each edge refreshes at an arbitrary polynomial rate $n^\gamma$, although we note that the approach of Bhamidi, Budhiraja and Ray could also give our Theorem \ref{thm:exceptional-components} with little extra work.
%We realise rate $n^\gamma$ on the unit interval by observing
%$\sG^{(n)}_{n^\gamma u}$ for $0\leq u\leq1$. 
Write $x_+:=\max\{x,0\}$.

\begin{theorem}\label{thm:exceptional-components}
For every fixed $\gamma\in\mathbb R$, as $n\to\infty$,
\begin{equation}\label{eq:polynomial-maximum}
\frac{\max_{0\leq u\leq1} L_1(\sG^{(n)}_{n^\gamma u})} {n^{2/3}\log^{1/3}n} \xrightarrow{\p} \bigl[8(\gamma+1/3)_+\bigr]^{1/3}.
\end{equation}
\end{theorem}

%The same limit holds on $[0,T]$ for any fixed $T>0$, since
%$n^{\gamma-\varepsilon}\leq Tn^\gamma\leq n^{\gamma+\varepsilon}$
%for all large $n$ and we can let $\varepsilon\downarrow0$.
%For $\gamma=0$ this gives the constant $2/3^{1/3}$ on every fixed
%time interval. 
When $\gamma\leq-1/3$, the maximum has instead order $n^{2/3}$ in probability, like the static graph. For a detailed study of the $\gamma=-1/3$ case, see \cite{rossignol2021scaling}. %(see \eqref{eq:slow-refresh-order} in the proof).

For our second result, we look at the dynamical graph process across different vertex set sizes, where the processes for different sizes are independent. For a refresh exponent $\gamma>{-1/3}$, $n\in\mathbb{N}$ and $\beta>0$, let
\[
\cE_n^{\gamma}(\beta):=\left\{u\in[0,1]: L_1(\sG_{n^\gamma u}^{(n)})>\beta n^{2/3}\log^{1/3}n\right\}.
\]

Along a sequence of graph sizes $2\leq n_1<n_2<\dots$, the times that are exceptional at infinitely many sizes form the set $\limsup_{k\to\infty}\cE^{\,\gamma}_{n_k}(\beta)$. The rate at which the sizes grow enters through the exponent
\begin{equation}\label{eq:size-exponent}
\tau:=\inf\Big\{a>0:\sum_{k\geq1}n_k^{-a}<\infty\Big\}\in [0,1].
\end{equation}
For example, if we take $n_k = 2^k$, or any other sequence of super-polynomial growth, then $\tau=0$.

We write $\dim_{\mathrm H}(A)$ for the Hausdorff dimension of the set $A$ and define $\dim_{\mathrm H}(\varnothing)=0$.

\begin{theorem}\label{thm:exceptional-dimension}
Fix $\gamma>-1/3$, $\beta>0$ and an increasing sequence of graph sizes $(n_k)_{k\ge 1}$. Then almost surely
\begin{equation}\label{eq:limsup-dimension}
\dim_{\mathrm H}\left(\limsup_{k\to\infty}\cE^{\,\gamma}_{n_k}(\beta)\right) =1\wedge\bigg[1-\frac{\beta^3/8-\tau}{\gamma+1/3}\bigg]_+.
\end{equation}
If $\beta^3/8>\gamma+1/3+\tau$, then almost surely $\cE^{\,\gamma}_{n_k}(\beta)$ is empty for all sufficiently large $k$.
\end{theorem}

For fixed $\gamma>-1/3$ and $0<x<1$, take $\beta=x[8(\gamma+1/3)]^{1/3}$. The threshold $\beta$ is then a fraction $x$ of the asymptotic maximum from Theorem~\ref{thm:exceptional-components}. For any fixed sequence with $\tau=0$, that is for a sequence of superpolynomial growth, the $\limsup$ of the exceptional times has dimension $1-x^3$ almost surely. The dimensionality prediction of Roberts and \c{S}eng\"ul was ambiguous, and is not true in general. However, this $\limsup$ over a superpolynomially growing sequence does give the same Hausdorff dimension as their prediction.

%For \(0<\beta^3/8<\gamma+1/3\), Theorem 1.3 and stationarity imply that the closures of the finite-size exceptional sets converge in probability to \([0,1]\) in the usual Hausdorff metric. At rate one this limit has dimension one, and the value \(1-3\beta^3/8\) conjectured by Roberts and \c{S}eng\"ul is recovered as the almost-sure dimension of the limsup along any fixed superpolynomial subsequence under independence across sizes.

%For an example above the typical maximum, take $\gamma=0$, all integer sizes
%and $\beta^3/8=7/6$. By Theorem~\ref{thm:exceptional-components}, the probability
%of any exceptional time at size $n$ tends to zero. Since $\tau=1$,
%the limsup has Hausdorff dimension $1-(7/6-1)/(1/3)=1/2$ almost surely
%by \eqref{eq:limsup-dimension}.

\subsection{Proof overview}

For the dimension upper bound, we use the short-interval argument of Roberts and \c{S}eng\"ul \cite{roberts18} to estimate the cost of covering the exceptional times at each graph size. Summing these costs along the chosen sequence of sizes brings in the exponent $\tau$.

For the lower bounds, the coupling of Lubetzky and Peled
\cite{lubetzky2022noise} represents the graphs at two times as conditionally
independent completions of a common subcritical graph, the same approach as Bhamidi, Budhiraja and Ray \cite{bhamidi2026sharp}. We tilt the breadth-first exploration clocks so that the queue stays busy long enough to discover a large component, and the cost of the tilt gives a moderate-deviation lower bound on the probability that the completed graph has such a component, uniformly over typical cores.

Then, we construct an occupation measure that gives more weight to exceptional times that were less likely given the graph a short time earlier. Below the threshold for the maximum, this controls correlations well enough that the total mass concentrates around one. The dimension lower bound can them come out of the same argument, through averaging these measures over independent graph sizes.

\section{The model and its common core}

In rate-one time $t$, write $\sG_t$ for the graph at a fixed size $n$. Fix $\beta>0$ and put $ K:=\beta n^{2/3}\log^{1/3}n. $

We use the common-core coupling also seen in Lubetzky and Peled
\cite[equations~(2.1)--(2.2) and Observation~2.1]{lubetzky2022noise}.
For $t\geq0$, let
\begin{equation}\label{eq:common-core-law}
H_t\sim G\left(n,\frac{e^{-t}}{n-1+e^{-t}}\right).
\end{equation}
For a deterministic graph $H$ on $[n]$, define $S_t(H)\geq H$ by retaining all edges of $H$ and adding each absent edge, independently, with probability
\[
\frac{1-e^{-t}}{n}.
\]

\begin{lemma}[Common-core decomposition]\label{lem:common-core}
For every $t\geq0$, there is a coupling in which, conditional on $H_t$, two graphs are independent and both have distribution $S_t(H_t)$, and their joint distribution is that of $(\sG_0,\sG_t)$.
\end{lemma}

Take $H_t$ as in \eqref{eq:common-core-law} and, conditional on $H_t$, form two independent copies of $S_t(H_t)$.  A specified edge is absent in either completion with probability
\[
\left(1-\frac{e^{-t}}{n-1+e^{-t}}\right) \left(1-\frac{1-e^{-t}}n\right) =1-\frac{1}{n},
\]
so each completion has law $G(n,1/n)$.  The probability that the edge is absent from both completions is
\[
\left(1-\frac{e^{-t}}{n-1+e^{-t}}\right) \left(1-\frac{1-e^{-t}}n\right)^2 =\left(1-\frac1n\right) \left(1-\frac{1-e^{-t}}n\right).
\]
This is also its probability of absence at both times $0,t$ in the stationary dynamics: given absence at time $0$, it is present at time $t$ with probability $(1-e^{-t})/n$. The marginals and this joint absence probability determine the law of the pair of binary edge states.  Independence across edges in both constructions then gives the claimed joint graph law.

We call $H_t$ the \emph{common-core} of $\sG_0$ and $\sG_t$, or sometimes simply the \emph{core}. Note that this core is not exactly the intersection of $\sG_0$ and $\sG_t$ but it is a subgraph of that intersection.

The following contraction is the one used by Lubetzky and Peled
\cite[Section~4.1, equations~(4.2)--(4.3)]{lubetzky2022noise}
to identify the completed component masses with those of a rank-one graph. For $t\geq0$, write
\begin{equation}\label{eq:edge-sprinkling-rate}
\lambda_t:=-\log\bigg(1-\frac{1-e^{-t}}n\bigg) =\log\left(\frac{n}{n-1+e^{-t}}\right).
\end{equation}

\begin{lemma}[Contracted edge completion]
\label{lem:contracted-edge-sprinkling}
Let $H$ be a deterministic graph on $[n]$, with components $\cC_1,\ldots,\cC_m$ of sizes $d_1,\ldots,d_m$.  Contract each $\cC_i$ to a vertex of weight $d_i$, and join two such vertices when $S_t(H)$ has at least one edge between their corresponding components. The resulting graph $\mathcal W_t$ has independent edges, with
\begin{equation}\label{eq:rank-one-kernel}
\p\bigl(\{i,j\}\in E(\mathcal W_t)\mid H\bigr) =1-\exp(-\lambda_t d_i d_j),\qquad i\ne j.
\end{equation}
Its components correspond bijectively to those of $S_t(H)$, and a component $A$ of $\mathcal W_t$ corresponds to a component of size $\sum_{i\in A}d_i$.
\end{lemma}

\begin{proof}
All $d_i d_j$ possible edges between distinct components $\cC_i$ and $\cC_j$ are absent in $H$.  Their sprinkling variables are independent, so the probability that none is added is
\[
\left(1-\frac{1-e^{-t}}n\right)^{d_i d_j} =\exp(-\lambda_t d_i d_j).
\]
Different unordered pairs of core components use disjoint sets of sprinkling variables, which proves independence.  Each $\cC_i$ is already connected.  Therefore paths in $S_t(H)$ induce paths between the corresponding vertices of $\mathcal W_t$, and conversely each path in $\mathcal W_t$ can be lifted to a path in $S_t(H)$. This proves the component correspondence.  Its size assertion follows because the core components partition $[n]$.
\end{proof}

The kernel \eqref{eq:rank-one-kernel} is associated with the multiplicative coalescent \cite{aldous1997}.

\begin{lemma}[A short time interval]\label{lem:short-interval}
For fixed $\beta>0$, uniformly over deterministic closed intervals $I\subseteq[0,\infty)$ of length at most $n^{-1/3}$,
\begin{equation}\label{eq:exceptional-one-interval}
\p\left(\max_{t\in I} L_1(\sG_t)>K\right) \leq n^{-\beta^3/8+o(1)} .
\end{equation}
\end{lemma}

\begin{proof}
We use the time-interval argument of \cite[Section~5]{roberts18}. Let $U_I$ contain every edge present at some time in $I$. The edges of $U_I$ are independent. An edge is absent throughout $I$ if it is absent at the left endpoint and no refresh during $I$ assigns it the value one. Such refreshes form a Poisson process of rate $1/n$, so the edge probability in $U_I$ is
\[
1-\left(1-\frac1n\right)e^{-|I|/n} \leq\frac1n+\frac{|I|}{n}\leq\frac1n+n^{-4/3}.
\]
Every $\sG_t$ with $t\in I$ is a subgraph of $U_I$, which is stochastically dominated by $G(n,n^{-1}+n^{-4/3})$. Apply the static tail estimate \cite[Proposition~3.1(b)]{roberts18} to this graph with $\lambda=1$ and $A_n=(\lfloor K\rfloor+1)/n^{2/3}$. The exponent is $-A_n^3/8+A_n^2/2-A_n/2$ and the logarithm of the prefactor is $O(\log\log n)$. Since $A_n=\beta\log^{1/3}n+O(n^{-2/3})$, we obtain
\[
\p\left(\max_{t\in I} L_1(\sG_t)>K\right) \leq\exp\bigg(-\frac{\beta^3}{8}\log n+O((\log n)^{2/3})\bigg). \qedhere
\]
\end{proof}

\section{Concentration of the common core}\label{sec:core-concentration}

Choose an auxiliary exponent  $0<\eta<\frac16$ and define $h:=n^{-1/3+\eta}$.

For a finite graph $H$, let ${\rm Comp}(H)$ be its set of connected components. For each integer $r\geq1$, write
\[
\Sigma_r(H):=\sum_{\cC\in{\rm Comp}(H)}|\cC|^r, \qquad \Sigma_r(t):=\Sigma_r(H_t).
\]
We shall use the core at the single time separation $h$. For a general separation $t\geq0$, the core law
\eqref{eq:common-core-law} can be written as $G(n,1-e^{-\tau_t})$ with
\begin{equation}\label{eq:core-logarithmic-parameter}
\tau_t:=-\log\bigg(1-\frac{e^{-t}}{n-1+e^{-t}}\bigg) =\log\bigg(\frac{n-1+e^{-t}}{n-1}\bigg).
\end{equation}
%Here $t$ measures elapsed time in the stationary dynamics and $\tau_t$ is the edge-arrival parameter of the common core.

\begin{proposition}[Power sums of the common core]
\label{prop:core-power-sums}
At lag $h$,
\begin{align}
\e\Sigma_2(h) &=\frac{n}{1-e^{-h}}\bigl(1+O(n^{-3\eta})\bigr),
 \label{eq:core-second-mean}\\
\e\Sigma_3(h) &=\frac{n}{(1-e^{-h})^3}\bigl(1+O(n^{-3\eta})\bigr).
 \label{eq:core-third-mean}
\end{align}
\end{proposition}

\begin{proof}
Expanding the logarithm in \eqref{eq:core-logarithmic-parameter} gives $n\tau_h=e^{-h}+O(n^{-1})$.  Since $1-e^{-h}\sim h$ and $nh\to\infty$,
\begin{equation}\label{eq:core-logarithmic-gap}
\delta_h:=1-n\tau_h=1-e^{-h}+O(n^{-1})\sim h.
\end{equation}
In particular, $\delta_h\ge h/2$ for all sufficiently large $n$, so $0\le\tau_h<1/n$.  Since $H_h\sim G(n,1-e^{-\tau_h})$, our $\Sigma_r(h)$ has the law of $S_r(\tau_h)$ in the notation of Janson and {\L}uczak.  Their mean formulas for $r=2$ and $r=3$
\cite[Theorems~3.3 and~3.4]{jansonluczak2008} give
\[
\e\Sigma_r(h)=\frac{n}{\delta_h^{2r-3}} \bigg(1+O\bigg(\frac{\tau_h}{\delta_h^3}\bigg)\bigg).
\]
The relative error is $O((nh^3)^{-1})=O(n^{-3\eta})$. By \eqref{eq:core-logarithmic-gap}, $\delta_h/(1-e^{-h})=1+O((nh)^{-1})$.  Since $(nh)^{-1}=h^2 n^{-3\eta}$, replacing $\delta_h$ by $1-e^{-h}$ in the denominator gives \eqref{eq:core-second-mean} and
\eqref{eq:core-third-mean}.
\end{proof}

The tolerance for the power sums below is chosen for the exploration drift.  At the mean values, the factor multiplying their relative errors has order
\[
\frac{\e\Sigma_2(h)}{(\e\Sigma_3(h))^{2/3}} \asymp\frac{n/h}{(n/h^3)^{2/3}}=n^{1/3}h=n^\eta.
\]
A relative error of $n^{-5\eta/4}$ thus contributes $O(n^{-\eta/4})$ on the drift scale. Let $\mathscr H_h$ be the set of graphs $H$ on $[n]$ such that
\begin{equation}\label{eq:good-core-class}
\max_{r\in\{2,3\}} \left|\frac{\Sigma_r(H)}{\e\Sigma_r(h)}-1\right| \leq n^{-5\eta/4}, \qquad L_1(H)\leq h^{-2}n^{\eta/2}.
\end{equation}

\begin{proposition}[Good-core concentration]
\label{prop:good-core-concentration}
For each fixed $0<\eta<1/6$, $ \p\bigl(H_h\notin\mathscr H_h\bigr)=o(1). $
\end{proposition}

\begin{proof}
For $r=2,3$, the variance bound of Janson and {\L}uczak
\cite[Theorem~4.1]{jansonluczak2008} gives
$\var\Sigma_r(h)\leq C_r n\delta_h^{-(4r-3)}$. By \eqref{eq:core-logarithmic-gap} and Proposition~\ref{prop:core-power-sums}, $\delta_h\sim h$ and $\e\Sigma_r(h)\asymp nh^{-(2r-3)}$.  Chebyshev's inequality gives
\[
\p\left(\left|\frac{\Sigma_r(h)}{\e\Sigma_r(h)}-1\right|>n^{-5\eta/4}\right) \leq \frac{n^{5\eta/2}\var\Sigma_r(h)}{(\e\Sigma_r(h))^2} \leq C\frac{n^{5\eta/2}}{nh^3} =Cn^{-\eta/2}.
\]
For the largest component, $L_1(H_h)^8\leq\Sigma_8(h)$ and
\cite[Lemma~3.2]{jansonluczak2008} gives
$\e\Sigma_8(h)\leq C n\delta_h^{-13}\leq C'nh^{-13}$. Markov's inequality now yields
\[
\p\bigl(L_1(H_h)> h^{-2}n^{\eta/2}\bigr) \leq h^{16}n^{-4\eta}\e\Sigma_8(h) \leq C'nh^3n^{-4\eta}=C'n^{-\eta}.
\]

Note that \eqref{eq:good-core-class} defines the class by 3 inequalities, so by taking the union bound on those 3 events
\[
\p\bigl(H_h\notin\mathscr H_h\bigr) \leq 2C n^{-\eta/2}+C'n^{-\eta}=o(1).\qedhere
\]
\end{proof}

\section{Exploration and an exponential moment}\label{sec:exploration}

Fix a core $H\in\mathscr H_h$ with component sizes $d_1,\ldots,d_m$ and write $\Sigma_k=\Sigma_k(H)$. We use the normalisation of Lubetzky and Peled \cite[Section~4.1, Lemma~4.2]{lubetzky2022noise}. With $\lambda_h$ as in \eqref{eq:edge-sprinkling-rate}, set
\[
a:=\frac{K\Sigma_3^{1/3}}{\Sigma_2},\qquad c:=\lambda_h\Sigma_2,\qquad \zeta_j:=\frac{d_j}{\Sigma_3^{1/3}},\qquad \zeta_{\max}:=\max_j\zeta_j,\qquad S:=\sum_j\zeta_j^2.
\]
The deterministic threshold is $a_n=K/n^{2/3}=\beta\log^{1/3}n$. We will also use the identities
\begin{equation}\label{eq:exploration-normalisations}
\sum_j\zeta_j^3=1,\qquad S=\frac{\Sigma_2}{\Sigma_3^{2/3}},\qquad \frac{K}{\Sigma_3^{1/3}}=aS,\qquad \lambda_hKd_j=ca\zeta_j.
\end{equation}

\begin{lemma}[Uniform estimates on good cores]\label{lem:good-core-scales}
Uniformly over $H\in\mathscr H_h$, as $n\to\infty$,
\begin{equation}\label{eq:normalised-component-threshold}
a^3=a_n^3+o(1).
\end{equation}
The errors in the exploration satisfy
\begin{equation}\label{eq:exploration-error-bounds}
a^3|c-1|=o(1),\qquad a^2|c-1|S=o(1),\qquad a^4\zeta_{\max}=o(1).
\end{equation}
\end{lemma}

\begin{proof}
On a good core, $\Sigma_2$ and $\Sigma_3$ are within relative error $n^{-5\eta/4}$ of their means by \eqref{eq:good-core-class}. The mean estimates in Proposition~\ref{prop:core-power-sums} have smaller relative error $O(n^{-3\eta})$, so uniformly over good cores,
\[
\Sigma_2=\frac{n}{1-e^{-h}}\bigl(1+O(n^{-5\eta/4})\bigr), \qquad \Sigma_3=\frac{n}{(1-e^{-h})^3}\bigl(1+O(n^{-5\eta/4})\bigr).
\]
Taking the cube root of the second estimate gives
\[
\Sigma_3^{1/3}=\frac{n^{1/3}}{1-e^{-h}}\bigl(1+O(n^{-5\eta/4})\bigr) \asymp n^{2/3-\eta},
\]
since $1-e^{-h}\sim h=n^{-1/3+\eta}$. In $a=K\Sigma_3^{1/3}/\Sigma_2$ the factors $(1-e^{-h})^{-1}$ cancel, giving $a=a_n(1+O(n^{-5\eta/4}))$.  Since $a_n^3=\beta^3\log n$, we obtain $a^3-a_n^3=O(n^{-5\eta/4}\log n)=o(1)$.

To bound the exploration drift, first estimate $c-1$.  Expanding the logarithm in \eqref{eq:edge-sprinkling-rate} gives
\[
\lambda_h=\frac{1-e^{-h}}n\bigl(1+O(h/n)\bigr).
\]
Multiplying by $\Sigma_2$ gives $c-1=O(n^{-5\eta/4}+h/n)=O(n^{-5\eta/4})$. The two power-sum estimates give
\[
S=\frac{\Sigma_2}{\Sigma_3^{2/3}} =n^{1/3}(1-e^{-h})\bigl(1+O(n^{-5\eta/4})\bigr)\sim n^\eta.
\]
Hence $|c-1|S=O(n^{-\eta/4})$.

For the largest normalised weight, the good-core condition
\eqref{eq:good-core-class} and the estimate $\Sigma_3^{1/3}\asymp n^{1/3}/h$
give
\[
\zeta_{\max}=\frac{L_1(H)}{\Sigma_3^{1/3}} \leq\frac{h^{-2}n^{\eta/2}}{\Sigma_3^{1/3}} =O\!\left(\frac{n^{\eta/2}}{n^{1/3}h}\right)=O(n^{-\eta/2}).
\]
Since $a\asymp(\log n)^{1/3}$, the above bounds immediately give \eqref{eq:exploration-error-bounds}.
\end{proof}

\begin{lemma}[A large component after completing a good core]
\label{lem:completion-lower-bound}
For every fixed $\beta>0$ and $0<\eta<1/6$,
\[
\inf_{H\in\mathscr H_h}\p\bigl(L_1(S_h(H))>K\bigr) \geq n^{-\beta^3/8-o(1)} .
\]
\end{lemma}

\begin{proof}
Fix $H\in\mathscr H_h$. By Lemma~\ref{lem:contracted-edge-sprinkling}, the completed component sizes are the component masses of $\mathcal W_h$. We use Limic's exponential-clock version \cite[Section~2]{limic2019} of Aldous's breadth-first exploration \cite[Section~3.1]{aldous1997}, assigning each vertex $j$ an independent exponential clock $E_j$ of rate $\lambda_h d_j$.

When the queue is empty, wait for the next clock to ring and take its vertex as a new root. Serve vertices in order of discovery, taking time $d_i$ to serve vertex $i$.
Thus each undiscovered $j$ joins the queue independently with probability $1-e^{-\lambda_h d_i d_j}$ during this service, exactly the probability of the corresponding edge in \eqref{eq:rank-one-kernel}.

Once the queue empties, every edge from a served vertex to an undiscovered one has been tested. Each uninterrupted period of service therefore lasts for the total mass of one component.

Fix $\delta>0$ and put $A=(1+\delta)a$. At time $u(1+\delta)K$, $0\leq u\leq1$, the total service required by the vertices whose clocks have rung minus the elapsed time is, by \eqref{eq:exploration-normalisations},
\[
\sum_j d_j\1_{\{E_j\leq u(1+\delta)K\}}-u(1+\delta)K =\Sigma_3^{1/3}\Bigl(\sum_j\zeta_j\1_{\{E_j\leq u(1+\delta)K\}}-uAS\Bigr) =:\Sigma_3^{1/3}Z(u).
\]
Its running infimum falls at unit rate in exploration time while the queue is empty and stays constant during service. Adding back the time spent idle gives the remaining service time
\[
\Sigma_3^{1/3}\left(Z(u)-\inf_{0\leq v\leq u} Z(v)\right).
\]

Let $\p$ be the joint law of the independent ringing times $E_1,\ldots,E_m$, one for each component of $H$. Define $\p_*$ by $\de\p_*/\de\p=e^{AZ(1)/2}/B$, where $B=\e e^{AZ(1)/2}$. Write $b_j=A\zeta_j$. Under $\p$, clock $j$ rings by time $(1+\delta)K$ with probability $1-e^{-(1+\delta)\lambda_h Kd_j}=1-e^{-cb_j}$ by
\eqref{eq:exploration-normalisations}. Independence of the clocks gives
\[
\log B=-\frac{A^2S}{2}+\sum_j\log(1+u_j),\qquad u_j=(1-e^{-cb_j})(e^{b_j/2}-1).
\]
By Lemma~\ref{lem:good-core-scales}, $c\to1$ and $\max_j b_j=o(1)$ uniformly over good cores. Hence
\begin{align*}
u_j &=\left(cb_j-\frac{c^2b_j^2}{2}+O(b_j^3)\right)
   \left(\frac{b_j}{2}+\frac{b_j^2}{8}+O(b_j^3)\right),\\
\log(1+u_j) &=u_j+O(u_j^2) =\frac{c}{2}b_j^2+\frac{c-2c^2}{8}b_j^3+O(b_j^4).
\end{align*}
Now $\sum_j b_j^2=A^2S$, $\sum_j b_j^3=A^3$ and $\sum_j b_j^4\leq A^4\zeta_{\max}\sum_j\zeta_j^3=o(1)$. Using \eqref{eq:exploration-error-bounds} gives
\begin{align*}
\log B
 &=\frac{c-1}{2}A^2S+\frac{c-2c^2}{8}A^3+o(1)\\
&=-\frac{A^3}{8}+O\bigl(|c-1|A^2S+|c-1|A^3\bigr)+o(1) =-\frac{A^3}{8}+o(1).
\end{align*}

The tilt factors over the clocks, so they remain independent. Uniformly for $0\leq u\leq1$,
\begin{align*}
F_j(u):=\p_*(E_j\leq u(1+\delta)K) &=\frac{e^{b_j/2}(1-e^{-cub_j})}
         {1+u_j}\\
&=cu b_j+\tfrac12(cu-c^2u^2)b_j^2+O(b_j^3).
\end{align*}
Since $\sum_j\zeta_j^3=1$, \eqref{eq:exploration-error-bounds} yields
\[
\e_*Z(u)=(c-1)uAS+\tfrac12(cu-c^2u^2)A^2+O(A^3\zeta_{\max}) =\tfrac12 A^2u(1-u)+o(1).
\]
Let $Z'$ be the walk obtained from an independent copy of the clocks under $\p_*$. For each path $z$,
\begin{equation}\label{anequation}
\sup_{0\leq u\leq1}|z(u)-\e_*Z(u)| =\sup_{0\leq u\leq1}\bigl|\e_*[z(u)-Z'(u)]\bigr| \leq \e_*\sup_{0\leq u\leq1}|z(u)-Z'(u)|.
\end{equation}
Write $I_j(u)=\1_{\{E_j\leq u(1+\delta)K\}}$ and let $I'_j(u)$ be the corresponding indicator for the copied clock, so that
\[
Z(u)-Z'(u) =\sum_j\zeta_j\bigl(I_j(u)-I'_j(u)\bigr).
\]

Let $(\varepsilon_j)$ be independent fair signs (a Rademacher sequence). Swapping clock $j$ with its copy reverses the sign of $I_j-I'_j$ at every $u$. Since the pairs can be swapped independently without changing their joint law, we may insert the signs $\varepsilon_j$ and apply the triangle inequality.
Thus by averaging \eqref{anequation} over $z\sim Z$
\begin{align*}
\e_*\sup_{0\leq u\leq1}|Z(u)-\e_*Z(u)|
 &\leq \e_*\sup_{0\leq u\leq1}\left|\sum_j\zeta_j(I_j(u)-I'_j(u))\right|\\
 &=\e_*\sup_{0\leq u\leq1}\left|\sum_j\varepsilon_j\zeta_j(I_j(u)-I'_j(u))\right|\\
&\leq 2\e_*\sup_{0\leq u\leq1}\left|\sum_j\varepsilon_j\zeta_j I_j(u)\right|.
\end{align*}
Applying Doob's $L^2$ maximal inequality to these partial sums, then averaging over the clocks and using Cauchy--Schwarz, gives
\[
\e_*\sup_{0\leq u\leq1}|Z(u)-\e_*Z(u)| \leq 4\e_*\bigg(\sum_j\zeta_j^2 I_j(1)\bigg)^{1/2} \leq 4\bigg(\sum_j\zeta_j^2 F_j(1)\bigg)^{1/2} =O\big(\sqrt A\big),
\]
since $F_j(1)\leq CA\zeta_j$ and $\sum_j\zeta_j^3=1$.

Choose $\epsilon>0$ with $(1-2\epsilon)(1+\delta)>1$. The bounds on the mean and on the fluctuations give, with tilted probability $1-o(1)$, both $|Z(1)|\leq A$ and $Z(u)>0$ throughout $[\epsilon,1-\epsilon]$. Since $Z(0)=0$, the queue stays busy for at least $(1-2\epsilon)(1+\delta)K$ consecutive units of exploration time, so one completed component has mass greater than $K$. Returning to the original clock law gives
\[
\p\bigl(L_1(S_h(H))>K\bigr) \geq B e^{-A^2/2}\bigl(1-o(1)\bigr) =n^{-(1+\delta)^3\beta^3/8+o(1)}
\]
by \eqref{eq:normalised-component-threshold}. The bound is uniform over good cores, and $\delta>0$ is arbitrary.
\end{proof}

We use the completion bound to construct an occupation measure for each fixed $\beta>0$ and $\gamma>-1/3$. Write $T=n^\gamma$, choose $0<\eta<\min\{1/6,\gamma+1/3\}$, and put $h=n^{-1/3+\eta}$. Let $A_t=\{L_1(\sG_t)>K\}$ for the two-sided stationary rate-one process. For a graph $G$ on $[n]$, put
\[
\pi_n(G)=\p(A_h\mid\sG_0=G),\qquad \ell_n=\frac12\inf_{H\in\mathscr H_h}\p\bigl(L_1(S_h(H))>K\bigr).
\]
By Lemma~\ref{lem:completion-lower-bound}, $\ell_n\geq n^{-\beta^3/8-o(1)}$. We take $n$ large enough that $\ell_n>0$. Define the weight and its mean by
\[
Z_t=\frac{\1_{A_t}}{\pi_n(\sG_{t-h})\vee\ell_n}, \qquad z_n=\e Z_0 .
\]
On the unit clock, the reweighted occupation measure is
\begin{equation}\label{eq:normalized-occupation-measure}
\mu_n(\de u)=\frac{Z_{n^\gamma u}}{z_n}\,\de u,\qquad 0\leq u\leq1 .
\end{equation}

\begin{lemma}[Reweighted occupation measure]\label{lem:reweighted-occupation}
We have $z_n\to1$, and for every nonnegative integrable function $f$ on $[0,1]$,
\[
\e\iint_{[0,1]^2} f(|u-w|)\,\mu_n(\de u)\mu_n(\de w) \leq\frac{2}{z_n}\left( \frac1{\ell_n}\int_0^{h/T}(1-v)f(v)\,\de v +\int_{h/T}^1(1-v)f(v)\,\de v\right).
\]
\end{lemma}

\begin{proof}
In the coupling of Lemma~\ref{lem:common-core}, conditional on $\sG_0$ and the common core $H_h$, the graph at time $h$ is a fresh completion of $H_h$. Hence
\begin{equation}\label{anotherequation}
\pi_n(\sG_0)\geq 2\ell_n\,\p(H_h\in\mathscr H_h\mid\sG_0).
\end{equation}
Using the above, then Markov's inequality and finally Proposition~\ref{prop:good-core-concentration} gives
\[
\p\bigl(\pi_n(\sG_0)<\ell_n\bigr) \leq\p\bigl(\p(H_h\notin\mathscr H_h\mid\sG_0)>1/2\bigr) \leq 2\p(H_h\notin\mathscr H_h)=o(1).
\]

Write $\cF_t$ for the history of the process up to time $t$. By the Markov property,
\[
\e[Z_t\mid\cF_{t-h}] =\frac{\pi_n(\sG_{t-h})}{\pi_n(\sG_{t-h})\vee\ell_n}\leq1 .
\]
The ratio is one when $\pi_n(\sG_{t-h})\geq\ell_n$, so stationarity and \eqref{anotherequation} give $1-o(1)\leq z_n\leq1$.

If $s\leq t-h$, the weight $Z_s$ is $\cF_{t-h}$-measurable, so
\[
\e[Z_sZ_t]=\e\bigl[Z_s\,\e[Z_t\mid\cF_{t-h}]\bigr]\leq z_n .
\]
For $t-h<s\leq t$, the bound $Z_t\leq\ell_n^{-1}$ gives $\e[Z_sZ_t]\leq z_n/\ell_n$. By Tonelli's theorem and symmetry, followed by stationarity and the substitution $v=w-u$,
\[
\begin{split}
\e\iint_{[0,1]^2} f(|u-w|)\,\mu_n(\de u)\mu_n(\de w) &=\frac{2}{z_n^2}\iint_{0\leq u\leq w\leq1}
     f(w-u)\,\e[Z_{Tu}Z_{Tw}]\,\de u\,\de w\\
&=\frac{2}{z_n^2}\int_0^1 f(v)\,\e[Z_0Z_{Tv}]\,
     \int_0^{1-v}\de u\,\de v\\
&\leq\frac{2}{z_n}\left( \frac1{\ell_n}\int_0^{h/T}(1-v)f(v)\,\de v +\int_{h/T}^1(1-v)f(v)\,\de v\right),
\end{split}
\]
using the bound $z_n/\ell_n$ for $Tv<h$ and $z_n$ for $Tv\geq h$.
\end{proof}

\begin{proof}[Proof of Theorem~\ref{thm:exceptional-components}]
Changing from unit-interval time $u$ to rate-one time $t=n^\gamma u$, put $T=n^\gamma$ and $M=\max_{0\leq t\leq T}L_1(\sG_t)$. For fixed $\beta>0$, let $K=\beta n^{2/3}\log^{1/3}n$ and write $b=\beta^3/8$. Cover $[0,T]$ by $\lceil Tn^{1/3}\rceil$ intervals of length at most $n^{-1/3}$. The single-interval estimate \eqref{eq:exceptional-one-interval} and a union bound give
\[
\p(M>K)\leq\lceil Tn^{1/3}\rceil\,n^{-b+o(1)} =n^{(\gamma+1/3)_+-b+o(1)}.
\]
This tends to zero for $b>(\gamma+1/3)_+$, proving the upper bound.

For the lower bound on $M$, suppose $\gamma>-1/3$, write $d=\gamma+1/3$, and fix $0<b<d$. Choose $0<\eta<\min\{1/6,d-b\}$, so that $h/T=n^{-(d-\eta)}$ and $\ell_n\geq n^{-b-o(1)}$. Since $\e\mu_n([0,1])=1$, Lemma~\ref{lem:reweighted-occupation} with $f=1$ gives
\begin{align*}
\var\bigl(\mu_n([0,1])\bigr) &\leq \frac{2}{z_n}\left( \frac1{\ell_n}\int_0^{h/T}(1-v)\,\de v
   +\int_{h/T}^1(1-v)\,\de v\right)-1\\
&\leq \frac{2h}{Tz_n\ell_n}+\frac1{z_n}-1\longrightarrow0,
\end{align*}
since $z_n\to1$ and $h/(T\ell_n)\leq n^{b-d+\eta+o(1)}$. On $\{M\leq K\}$ the measure has zero mass. Consequently
\[
\p(M\leq K)\leq \p\bigl(\mu_n([0,1])=0\bigr) \leq \var\bigl(\mu_n([0,1])\bigr)\longrightarrow0 . \qedhere
\]
\end{proof}

\section{Dimension upper bounds}
\label{sec:exceptional-covers}

Under the hypotheses of Theorem~\ref{thm:exceptional-dimension}, put $b=\beta^3/8$ and $d=\gamma+1/3$. We prove that almost surely
\begin{equation}\label{eq:dimension-upper-bound}
\dim_{\mathrm H}\left(\limsup_{k\to\infty}\cE^{\,\gamma}_{n_k}(\beta)\right) \leq 1\wedge\left(1-\frac{b-\tau}{d}\right)_+.
\end{equation}

\begin{proof}[Proof of \eqref{eq:dimension-upper-bound}]
Fix $c\geq0$ with $c>1-(b-\tau)/d$ and choose $\tau<a<b-d(1-c)$.

Let $\delta_n=1/\lceil n^d\rceil$ and let $\cI_n(\beta)$ consist of the grid intervals $[j\delta_n,(j+1)\delta_n]$, $0\leq j<\lceil n^d\rceil$, that intersect $\cE^{\,\gamma}_n(\beta)$. Each grid interval corresponds to an interval of length $n^\gamma\delta_n\leq n^{-1/3}$ for the rate-one dynamics. By stationarity and \eqref{eq:exceptional-one-interval}, it intersects $\cE^{\,\gamma}_n(\beta)$ with probability at most $n^{-b+o(1)}$. Summing over the $1/\delta_n$ grid intervals gives
\[
\e\sum_{I\in\cI_n(\beta)}|I|^c \leq \delta_n^{c-1}n^{-b+o(1)} =n^{d(1-c)-b+o(1)} \leq n^{-a}
\]
for all sufficiently large $n$. Since $\sum_k n_k^{-a}<\infty$ by the definition of $\tau$, almost surely
\[
\sum_{k\geq1}\sum_{I\in\cI_{n_k}(\beta)}|I|^c<\infty.
\]
If $b>d+\tau$, we may take $c=0$, and the sum then counts all selected grid intervals across the sizes $n_k$. Almost surely it is finite, so $\cE^{\,\gamma}_{n_k}(\beta)$ is empty for all sufficiently large $k$.

For $c>0$, let $\mathcal H^c_\delta(A)$ be the infimum of $\sum_i |I_i|^c$ over all countable covers of $A$ by intervals $I_i$ of length at most $\delta$. Its limit as $\delta\downarrow0$ is the $c$-dimensional Hausdorff measure $\mathcal H^c(A)$. For each $j$, the intervals selected at sizes $n_k$ with $k\geq j$ cover the $\limsup$ and have length at most $\delta_{n_j}$. Hence
\[
\mathcal H^c_{\delta_{n_j}}\left(\limsup_{k\to\infty}\cE^{\,\gamma}_{n_k}(\beta)\right) \leq \sum_{k\geq j}\sum_{I\in\cI_{n_k}(\beta)}|I|^c \longrightarrow 0 \qquad\text{almost surely}.
\]
Since $\delta_{n_j}\to0$, the $c$-dimensional Hausdorff measure of the $\limsup$ vanishes almost surely. Taking a countable sequence of positive $c$ decreasing to $(1-(b-\tau)/d)_+$ proves \eqref{eq:dimension-upper-bound}.
%In particular, at $b=d+\tau$ the dimension is zero.
\end{proof}

\section{Dimension lower bounds}
\label{sec:exceptional-energy}

It remains to prove the lower bound when $b<d+\tau$, where $b=\beta^3/8$ and $d=\gamma+1/3$. We use independent two-sided stationary graph processes across sizes and the reweighted occupation measures $\mu_n$ defined in \eqref{eq:normalized-occupation-measure}. Note that the density of $\mu_n$ vanishes outside $\cE^{\,\gamma}_n(\beta)$ and $\e\mu_n=\cL$, where $\cL$ is the Lebesgue measure on $[0,1]$.

For $0<r<1$ and a finite positive measure $\nu$ on $[0,1]$, write
\[
I_r(\nu)=\iint_{[0,1]^2}|u-v|^{-r}\,\nu(\de u)\nu(\de v).
\]

\begin{lemma}[Averaging over independent sizes]\label{lem:block-occupation}
Under the hypotheses of Theorem~\ref{thm:exceptional-dimension}, fix \[0<r<1\wedge(1-(b-\tau)/d).\] For each sufficiently small fixed $\eta>0$, let $\mu_n$ be the occupation measures constructed with $h=n^{-1/3+\eta}$. There exist successive disjoint finite blocks $B_j$ of sizes from $(n_k)$ and weighted averages $\nu_j$ of the measures $\mu_n$, $n\in B_j$, such that almost surely
\[
\nu_j\stackrel{(\mathrm{w})}{\longrightarrow} \cL,\qquad \liminf_{j\to\infty}I_r(\nu_j)<\infty .
\]
\end{lemma}

\begin{proof}
If $b-d(1-r)<0$, take $a=0$. Otherwise our choice of $r$ gives $b-d(1-r)<\tau$, so we can take $b-d(1-r)<a<\tau$. In both cases $b-d(1-r)<a$, so $b-(d-\eta)(1-r)<a$ for every sufficiently small $0<\eta<\min\{1/6,d\}$. Lemma~\ref{lem:reweighted-occupation} with $f(v)=v^{-r}$ gives
\begin{align*}
\e I_r(\mu_n) &\leq\frac{2}{z_n}\left( \frac1{\ell_n}\int_0^{h/T}(1-v)v^{-r}\,\de v
   +\int_{h/T}^1(1-v)v^{-r}\,\de v\right)\\
&\leq\frac{2}{(1-r)z_n}\left( \frac{(h/T)^{1-r}}{\ell_n}+\frac1{2-r}\right)\leq Cn^a
\end{align*}
for all sufficiently large $n$, since $z_n\to1$, $h/T=n^{-(d-\eta)}$, and $(h/T)^{1-r}/\ell_n\leq n^{b-(d-\eta)(1-r)+o(1)}$.

When $0\leq a<\tau$ the series $\sum_k n_k^{-a}$ diverges, by \eqref{eq:size-exponent}. Discard finitely many initial sizes and take the remaining sizes in order, adding them to $B_j$ until their total weight first reaches $2^j$. Set
\[
W_j=\sum_{n\in B_j}n^{-a}\geq2^j,\qquad \nu_j=\frac{1}{W_j}\sum_{n\in B_j}n^{-a}\mu_n .
\]

For $x\in[0,1]$, we have $\e\mu_n([0,x])=x$ and $\mu_n([0,x])^2\leq I_r(\mu_n)$, since $|u-v|^{-r}\geq1$ on the unit interval. Independence across sizes therefore gives
\[
\e\bigl|\nu_j([0,x])-x\bigr|^2 =\frac1{W_j^2}\sum_{n\in B_j}n^{-2a}\var\bigl(\mu_n([0,x])\bigr) \leq\frac{C}{W_j}.
\]
Since $W_j\geq 2^j$, the series $\sum_j|\nu_j([0,x])-x|^2$ has finite expectation for each fixed $x$. Thus with probability one $\nu_j([0,x])\to x$ for every rational $x\in[0,1]$, by countability. Squeezing between rational endpoints gives the same convergence for every $x\in[0,1]$, which proves weak convergence to $\cL$.

For distinct sizes $n,\ell$, independence and Tonelli's theorem give
\[
\e\iint |u-v|^{-r}\,\mu_n(\de u)\mu_\ell(\de v)=I_r(\cL).
\]
The sum of the coefficients of these mixed terms in $I_r(\nu_j)$ is at most one. Hence
\[
\e I_r(\nu_j) \leq I_r(\cL)+\frac1{W_j^2}\sum_{n\in B_j}n^{-2a}\,\e I_r(\mu_n) \leq I_r(\cL)+\frac{C}{W_j}.
\]
Fatou's lemma gives $\e[\liminf_j I_r(\nu_j)]\leq I_r(\cL)<\infty$.
\end{proof}

\begin{proof}[Proof of Theorem~\ref{thm:exceptional-dimension}]
For $b\geq d+\tau$ the result follows from Section~\ref{sec:exceptional-covers}. Suppose $b<d+\tau$. Fix $0<r<1\wedge(1-(b-\tau)/d)$, and take the blocks and measures from Lemma~\ref{lem:block-occupation}. Let $U_j$ be the union over $n\in B_j$ of the interiors of $\cE^{\,\gamma}_n(\beta)$ relative to $[0,1]$.
%Every exceptional time between refreshes is an interior point because the graph
%is locally constant there. 
%The refresh times have zero $\mu_n$-mass since
%$\mu_n$ has a density, so $\nu_j([0,1]\setminus U_j)=0$.

Fix a realisation in the probability-one event of Lemma~\ref{lem:block-occupation}. Since $\liminf_j I_r(\nu_j)<\infty$, we can choose a subsequence $(j_i)$ for this realisation with $\sup_i I_r(\nu_{j_i})<\infty$. Since $\nu_{j_i}([0,1])\to1$, the normalised measures $\nu_{j_i}/\nu_{j_i}([0,1])$ are probability measures converging weakly to $\cL$. Their supports lie in $\overline{U_{j_i}}$ and their $r$-energies $I_r(\nu_{j_i})/\nu_{j_i}([0,1])^2$ are uniformly bounded.

Lebesgue measure gives positive mass to every interval of positive length and satisfies the density condition of Persson and Reeve with $C_\varepsilon=1$ for every $\varepsilon>0$. Their large-intersection theorem \cite[Theorem~1.1]{perssonreeve2015} therefore gives
\[
r\leq \dim_{\mathrm H}\bigg(\limsup_{i\to\infty} U_{j_i}\bigg) \leq \dim_{\mathrm H}\bigg(\limsup_{k\to\infty}\cE^{\,\gamma}_{n_k}(\beta)\bigg),
\]
since a time in infinitely many $U_{j_i}$ is exceptional at a size in each of infinitely many disjoint blocks. Take a deterministic sequence $0<r_m\uparrow 1\wedge(1-(b-\tau)/d)$, choosing $\eta$ and the blocks separately for each $r_m$. Each $r_m$ bounds the dimension of the same $\limsup$ set from below almost surely. Since there are countably many such bounds, with probability one they all hold, and we may let $m\to\infty$. Together with \eqref{eq:dimension-upper-bound}, this proves \eqref{eq:limsup-dimension}.
\end{proof}

\subsection*{Statement on AI Use}

The authors used a large language model (ChatGPT Astra 6.2) during the preparation of this manuscript for mathematical, editorial and expository support. The main idea for the proof was human generated, with all three authors collaborating at a whiteboard. All AI-generated suggestions were reviewed, revised, and approved by the authors, who take full responsibility for the content of the manuscript. The authors will continue to check and revise this draft.

 \printbibliography

\end{document}